\documentclass[11pt]{amsart}
\usepackage[utf8]{inputenc}
\usepackage[T1]{fontenc}
\usepackage[british]{babel}
\usepackage{amsmath,amssymb,amsthm}
\usepackage{url}

\newtheorem{theorem}{Theorem}
\newtheorem{corollary}[theorem]{Corollary}
\newtheorem{proposition}[theorem]{Proposition}

\begin{document}

\title{Topology of the growth set of non-decreasing functions}

\author{Ricardo Coutinho}
\address{Grupo de Física Matemática, Universidade de Lisboa, and
Departamento de Matemática, Instituto Superior Técnico, Universidade de
Lisboa, Av.\ Rovisco Pais 1, 1049-001 Lisboa, Portugal}
\email{Ricardo.Coutinho@tecnico.ulisboa.pt}


\begin{abstract}
Given a non-decreasing real function of a real variable, the set of its
one-sided growth points is called its growth set. It is easy to check that
this set is always closed and that, if in addition the function is
continuous, it has no isolated points. Conversely, we prove in this paper
that every non-empty closed set of real numbers without isolated points is
the growth set of a continuous function, and that, even if it has isolated
points, it is the growth set of a discontinuous function.
\end{abstract}

\maketitle

Given a non-decreasing function $f:\mathbb{R\rightarrow R}$, the growth set
of $f$ is the set defined by
\[
\mathbf{Sd}\left(  f\right)  =\left\{  x\in\mathbb{R}:\ \forall\delta>0\quad
f\left(  x-\delta\right)  <f\left(  x+\delta\right)  \right\}  .
\]
This set coincides with the support of the Lebesgue--Stieltjes measure $df$
associated with $f$ (in probability theory, it is the set of points of
increase of a distribution function), which justifies the notation; however,
no measure theory will be used in what follows.

Since $f$ is non-decreasing, the complement of this set is
\[
\mathbb{R}\setminus\mathbf{Sd}\left(  f\right)  =\left\{  x\in\mathbb{R}%
:\ \exists\delta>0\quad\left\vert y-x\right\vert <\delta\ \Rightarrow
\ f\left(  y\right)  =f\left(  x\right)  \right\}  ,
\]
which is clearly open; it can be written as a countable union of maximal
open intervals on which $f$ is constant. We conclude that $\mathbf{Sd}\left(  f\right)  $ is always a closed set.

If $x$ is an isolated point of $\mathbf{Sd}\left(  f\right)  $, then there
exists $\delta>0$ such that $f$ is constant on $\left]  x-\delta,x\right[  $
and also on $\left]  x,x+\delta\right[  $, and since $x\in\mathbf{Sd}\left(  f\right)  $ these constants are different, that is, $f$ has unequal one-sided limits at $x$, so it is discontinuous there.

Therefore, if in addition the function $f$ is continuous, then
$\mathbf{Sd}\left(  f\right)  $ is not only closed but also contains no
isolated points. A closed set without isolated points is called a perfect
set.

We shall show in this paper that, given any perfect set $P\subset
\mathbb{R}$, there exists a continuous non-decreasing function
$f:\mathbb{R\rightarrow R}$ such that $\mathbf{Sd}\left(  f\right)  =P$.

The strategy will be to prove the result first under additional
conditions on $P$, and then to use these preliminary propositions to prove
the result in full generality (Theorem \ref{Theo}).

Finally, we show in Proposition \ref{Pro3} (independently of the previous
results) that for any non-empty closed set $F\subset\mathbb{R}$, with or
without isolated points, there exists a discontinuous function whose growth
set coincides with the closure of its set of points of discontinuity and
with $F$.

Let us begin by showing that the result holds when $P$ is a Cantor set
(perfect, non-empty, bounded and with empty interior), by constructing an
associated Cantor function (continuous, with zero derivative outside the set
$P$).

\begin{proposition}
\label{Pro1}If $P\subset\mathbb{R}$ is perfect, non-empty, bounded and has
empty interior, then there exists a non-decreasing continuous function
$f:\mathbb{R}\rightarrow\left[  0,1\right]  $ such that $\mathbf{Sd}\left(  f\right)  =P$.
\end{proposition}

\begin{proof}
Given $P$ as above, let
\[
a=\min P\quad\text{and}\quad b=\max P.
\]
These numbers exist because $P$ is closed, bounded and non-empty; and $a<b$
because $P$ has no isolated points.

Since $\left[  a,b\right]  \setminus P$ is an open set, it is a countable
union of disjoint (non-empty) open intervals, and since $P$ has no isolated
points and its interior is empty, this union of intervals is infinite, that
is,
\[
\left[  a,b\right]  \setminus P=\bigcup\limits_{k=1}^{\infty}\left]
\alpha_{k},\beta_{k}\right[
\]
with $a<\alpha_{k}<\beta_{k}<b$. Since the intervals $\left]  \alpha
_{k},\beta_{k}\right[  $ are disjoint, they are the connected components of
$\left[  a,b\right]  \setminus P$, and $\alpha_{k},\beta_{k}\in P$. Since $P$
has no isolated points, the intervals $\left[  \alpha_{k},\beta_{k}\right]  $
are also pairwise disjoint.

For notational convenience, set $\alpha_{-1}=a-1$, $\beta_{-1}=a$,
$\alpha_{0}=b$ and $\beta_{0}=b+1$, and define recursively, for each integer
$m\geqslant1$,
\[
\ell_{m}=\max\left\{  \beta_{k}:\ -1\leqslant k<m\ \wedge\ \beta_{k}%
<\alpha_{m}\right\}
\]
and
\[
r_{m}=\min\left\{  \alpha_{k}:\ 0\leqslant k<m\ \wedge\ \beta_{m}<\alpha
_{k}\right\}  .
\]

This defines sequences of integers $i_{n}$ and $j_{n}$ (for $n\geqslant1$)
such that $i_{n}<n$, $j_{n}<n$,
\[
\ell_{m}=\beta_{i_{m}}\quad\text{and}\quad r_{m}=\alpha_{j_{m}}.
\]

In particular $\left]  \ell_{1},r_{1}\right[  =\left]  a,b\right[  $. Note
that $\left[  \alpha_{m},\beta_{m}\right]  \subset\left]  \ell_{m}%
,r_{m}\right[  $, and that for $k\geqslant1$ we have
\[
\left[  \alpha_{k},\beta_{k}\right]  \subset\left]  \ell_{m},r_{m}\right[
\Rightarrow k\geqslant m.
\]
In particular $\left[  \alpha_{m},\beta_{m}\right]  \cap\left]  \ell_{k}%
,r_{k}\right[  =\varnothing$ if $k>m$.

We now define recursively a sequence of functions $\left(  f_{m}\right)
_{m\geqslant0}$:
\[
f_{0}\left(  x\right)  =\left\{
\begin{array}
[c]{ccc}%
0 & \text{if} & x<b\\
1 & \text{if} & b\leqslant x
\end{array}
\right.
\]
and, once the function $f_{m-1}$ has been defined, we construct $f_{m}$, for
each $m\geqslant1$, as follows:
\[
f_{m}\left(  x\right)  =\left\{
\begin{array}
[c]{ccc}%
f_{m-1}\left(  x\right)  & \text{if} & x\notin\left]  \ell_{m},r_{m}\right[ \\
&  & \\
\frac{1}{2}\left(  f_{m-1}\left(  \ell_{m}\right)  +f_{m-1}\left(
r_{m}\right)  \right)  & \text{if} & x\in\left]  \ell_{m},r_{m}\right[
\end{array}
\right.  \ .
\]
Since $f_{m-1}$ is non-decreasing, so is $f_{m}$. Likewise, by induction (on
$m$) we conclude that if $-1\leqslant n,n^{\prime}\leqslant m$, then
$\beta_{n}<\alpha_{n^{\prime}}\Rightarrow f_{m}\left(  \beta_{n}\right)
<f_{m}\left(  \alpha_{n^{\prime}}\right)  $; in particular $f_{m}\left(
\ell_{m}\right)  <f_{m}\left(  r_{m}\right)  $.

By construction, for each $k\geqslant1$ the function $f_{m}$ is constant on
each interval $\left[  \alpha_{k},\beta_{k}\right]  $, with the same value
for every $m\geqslant k$ (that is, $f_{m}\left(  x\right)  =f_{k}\left(
\alpha_{k}\right)  $ if $x\in\left[  \alpha_{k},\beta_{k}\right]  $ and
$k\leqslant m$); hence $\left(  f_{m}\right)  _{m\geqslant0}$ converges on
the union of these intervals (and on $\mathbb{R}\setminus\left]  a,b\right[
$) to a non-decreasing function $f$ which is constant on each of these
intervals (and on $\left]  -\infty,a\right]  $ and on $\left[  b,+\infty
\right[  $). Therefore, if $x\in\left[  \alpha_{m},\beta_{m}\right]  $, we
have $f\left(  x\right)  =f_{m}\left(  x\right)  $, and from the recursive
definition of $f_{m}$ we have $f_{m}\left(  x\right)  =\frac{1}{2}\left(
f\left(  \ell_{m}\right)  +f\left(  r_{m}\right)  \right)  $ for $x\in\left]
\ell_{m},r_{m}\right[  $.

Fix $y\in P$. Using this value of $y$ we shall construct recursively a
sequence of integers $m_{k}$ such that $y\in\left[  \ell_{m_{k}},r_{m_{k}%
}\right]  $, $k\mapsto\ell_{m_{k}}$ is non-decreasing, $k\mapsto r_{m_{k}}$
is non-increasing and
\[
f(r_{m_{k}})-f(\ell_{m_{k}})=\frac{1}{2^{k}}.
\]
Let $m_{0}=1$ (so that $y\in\left[  \ell_{m_{0}},r_{m_{0}}\right]  $ and
$f(r_{m_{0}})-f(\ell_{m_{0}})=f_{1}\left(  b\right)  -f_{1}\left(  a\right)
=1$). If $m_{k}$ has already been constructed up to some $k\geqslant0$, then
$y\in\left[  \ell_{m_{k}},r_{m_{k}}\right]  =\left[  \beta_{i_{m_{k}}}%
,\alpha_{j_{m_{k}}}\right]  \supset\left[  \alpha_{m_{k}},\beta_{m_{k}%
}\right]  $ and we have
\[
\beta_{i_{m_{k}}}\leqslant y\leqslant\alpha_{m_{k}}\quad\text{or}\quad
\beta_{m_{k}}\leqslant y\leqslant\alpha_{j_{m_{k}}}.
\]
Note that, by construction,
$f\left(  \alpha_{m_{k}}\right)  =f\left(  \beta_{m_{k}}\right)
=\frac{1}{2}\left(  f(\ell_{m_{k}})+f(r_{m_{k}})\right)  $.

\textbf{a)} If $\beta_{i_{m_{k}}}\leqslant y\leqslant\alpha_{m_{k}}$, let
\[
m_{k+1}=\min\left\{  n:\left[  \alpha_{n},\beta_{n}\right]  \subset\left]
\beta_{i_{m_{k}}},\alpha_{m_{k}}\right[  \right\}  .
\]
From the definition of $\ell_{m_{k+1}}$ and $r_{m_{k+1}}$ we obtain
$m_{k+1}>m_{k}$ and $y\in\left[  \beta_{i_{m_{k}}},\alpha_{m_{k}}\right]
=\left[  \ell_{m_{k+1}},r_{m_{k+1}}\right]  \subsetneq\left[  \ell_{m_{k}%
},r_{m_{k}}\right]  $. Moreover,
\begin{align*}
f(r_{m_{k+1}})-f(\ell_{m_{k+1}})  &  =f(\alpha_{m_{k}})-f(\beta_{i_{m_{k}}})\\
&  =\frac{1}{2}\left(  f(\ell_{m_{k}})+f(r_{m_{k}})\right)  -f(\ell_{m_{k}})\\
&  =\frac{1}{2}\left(  f(r_{m_{k}})-f(\ell_{m_{k}})\right)  =\frac{1}{2^{k+1}%
}.
\end{align*}

\textbf{b)} If $\beta_{m_{k}}\leqslant y\leqslant\alpha_{j_{m_{k}}}$, let
\[
m_{k+1}=\min\left\{  n:\left[  \alpha_{n},\beta_{n}\right]  \subset\left]
\beta_{m_{k}},\alpha_{j_{m_{k}}}\right[  \right\}  .
\]
Then $m_{k+1}>m_{k}$ and $y\in\left[  \beta_{m_{k}},\alpha_{j_{m_{k}}%
}\right]  =\left[  \ell_{m_{k+1}},r_{m_{k+1}}\right]  \subsetneq\left[
\ell_{m_{k}},r_{m_{k}}\right]  $. Moreover,
\begin{align*}
f(r_{m_{k+1}})-f(\ell_{m_{k+1}})  &  =f(\alpha_{j_{m_{k}}})-f(\beta_{m_{k}})\\
&  =f(r_{m_{k}})-\frac{1}{2}\left(  f(\ell_{m_{k}})+f(r_{m_{k}})\right) \\
&  =\frac{1}{2}\left(  f(r_{m_{k}})-f(\ell_{m_{k}})\right)  =\frac{1}{2^{k+1}%
}.
\end{align*}

Hence, for each $y\in P$, we have defined these sequences $\ell_{m_{k}}$ and
$r_{m_{k}}$. Then, by the monotonicity of $f_{n}$, we have, for $n$
sufficiently large,
\[
f(\ell_{m_{k}})\leqslant f_{n}(y)\leqslant f(r_{m_{k}})\ ,
\]
and therefore we obtain $f\left(  y\right)  =\lim\limits_{n}f_{n}\left(
y\right)  =\lim\limits_{k}f(\ell_{m_{k}})=\lim\limits_{k}f(r_{m_{k}})$. We
conclude that $f_{n}$ converges on $\mathbb{R}$ to a non-decreasing function
$f$ which is constant on each interval $\left[  \alpha_{k},\beta_{k}\right]
$ and therefore continuous on $\mathbb{R}\setminus P$.

On the other hand, since $P$ is closed and $\ell_{m_{k}},r_{m_{k}}\in P$, we
obtain $\bar{\ell}=\lim\limits_{k}\ell_{m_{k}}\in P$ and $\bar{r}%
=\lim\limits_{k}r_{m_{k}}\in P$, and we can write $\ell_{m_{k}}\leqslant
\bar{\ell}\leqslant y\leqslant\bar{r}\leqslant r_{m_{k}}$. Suppose, for a
contradiction, that $\bar{\ell}<\bar{r}$. Since $P$ has empty interior, for
some $n$ we would have (for every $k$)
\[
\left[  \alpha_{n},\beta_{n}\right]  \subset\left[  \bar{\ell},\bar{r}\right]
\subset\left[  \ell_{m_{k}},r_{m_{k}}\right]  .
\]
But since neither $\alpha_{n}=\ell_{m_{k}}=\beta_{i_{m_{k}}}$ nor $\beta
_{n}=r_{m_{k}}=\alpha_{j_{m_{k}}}$ can occur (since the intervals $\left[
\alpha_{k},\beta_{k}\right]  $ are disjoint, a left endpoint is never equal
to a right endpoint), we would have $\left[  \alpha_{n},\beta_{n}\right]
\subset\left]  \ell_{m_{k}},r_{m_{k}}\right[  $ and therefore $n\geqslant
m_{k}$ for every $k$, which is impossible. We conclude that $\bar{\ell}%
=\bar{r}$ and therefore $\lim\limits_{k}\ell_{m_{k}}=\lim\limits_{k}r_{m_{k}%
}=y$.

Since $\ell_{m_{k}}\leqslant y\leqslant r_{m_{k}}$, $\ell_{m_{k}}<r_{m_{k}}$,
$\lim\limits_{k}\ell_{m_{k}}=\lim\limits_{k}r_{m_{k}}=y$ and
\[
f\left(  \ell_{m_{k}}\right)  <f\left(  r_{m_{k}}\right)  \ ,
\]
we see that $y\in\mathbf{Sd}\left(  f\right)  $. On the other hand, since we
have already seen that $f$ is constant on each interval $\left]  \alpha
_{k},\beta_{k}\right[  $ (and on $\left]  -\infty,a\right]  $ and on
$\left[  b,+\infty\right[  $), we conclude that $P=\mathbf{Sd}\left(  f\right)  $.

It only remains to check that $f$ is continuous at this arbitrary $y\in P$.
Given $\varepsilon>0$, let $k$ be such that $2^{-k}<\varepsilon$ and
consider the indices $i$ and $j$ such that $\beta_{i}=\ell_{m_{k}}$ and
$\alpha_{j}=r_{m_{k}}$ (that is, $i=i_{m_{k}}$ and $j=j_{m_{k}}$). Define
\[
\delta=\min\left\{  \beta_{i}-\alpha_{i},\beta_{j}-\alpha_{j}\right\}  \ .
\]
Then, if $x$ is such that $y-\delta<x<y+\delta$, we obtain $\beta_{i}%
-\delta<x<\alpha_{j}+\delta$ and therefore $\alpha_{i}<x<\beta_{j}$, so that
\[
f\left(  \alpha_{i}\right)  =f\left(  \beta_{i}\right)  \leqslant f\left(
x\right)  \leqslant f\left(  \alpha_{j}\right)  =f\left(  \beta_{j}\right)
\ .
\]
Hence, if $\left\vert y-x\right\vert <\delta$, we get
\[
\left\vert f\left(  y\right)  -f\left(  x\right)  \right\vert \leqslant
f\left(  r_{m_{k}}\right)  -f\left(  \ell_{m_{k}}\right)  =2^{-k}%
<\varepsilon\ ,
\]
which proves that $f$ is continuous at $y$.
\end{proof}

We shall now generalise the preceding proposition by removing the condition
that $P$ has empty interior. We shall use the following notation: given a
set $A\subset\mathbb{R}$, its interior is denoted by $A^{\circ}$ and its
closure by $\overline{A}$.

\begin{proposition}
\label{Pro2}If $P\subset\mathbb{R}$ is perfect and bounded, then there exists
a non-decreasing continuous function $f:\mathbb{R}\rightarrow\left[
0,1\right]  $ such that $\mathbf{Sd}\left(  f\right)  =P$.
\end{proposition}

\begin{proof}
Let $P^{\circ}$ be the interior of $P$. Since it is an open subset of
$\mathbb{R}$, it is a countable union of disjoint open intervals:
\[
P^{\circ}=\bigcup\limits_{k\in J}\left]  \alpha_{k},\beta_{k}\right[  \ ,
\]
with $J\subset\mathbb{N}$ (infinite, finite or empty), $\alpha_{k}<\beta_{k}$
and $\alpha_{k},\beta_{k}\in P$.

If $J\neq\emptyset$, define
\[
g\left(  x\right)  =\sum\limits_{k\in J}\frac{1}{2^{k}}\min\left\{
1,\max\left\{  0,\frac{x-\alpha_{k}}{\beta_{k}-\alpha_{k}}\right\}  \right\}
\]
and let $g$ be the zero function if $J$ is empty. It is immediate to check
that $g$ is continuous and non-decreasing, with $\mathbf{Sd}\left(  g\right)
=\overline{P^{\circ}}$.

Now consider
\[
H=\overline{P\setminus\overline{P^{\circ}}}.
\]
This set is closed, bounded, with empty interior and without isolated points
(because $P$ has no isolated points: if $x$ were an isolated point of $H$,
then we would have $x\in P\setminus\overline{P^{\circ}}$, and there would be
a neighbourhood of $x$ disjoint from $\overline{P^{\circ}}$, so that $x$
would be isolated in $P$). If $H$ is empty, let $h$ be the zero function;
otherwise, let $h$ be a non-decreasing continuous function such that
$\mathbf{Sd}\left(  h\right)  =H$, whose existence is guaranteed by
Proposition \ref{Pro1}.

Then the growth set of the function $g+h$ is
\[
\mathbf{Sd}\left(  g+h\right)  =\mathbf{Sd}\left(  g\right)  \cup
\mathbf{Sd}\left(  h\right)  =P\ .
\]
If $P$ is empty, $f$ is the zero function; otherwise we may take
$f=\frac{1}{M}\left(  g+h\right)  $, where $M=g\left(  m\right)  +h\left(
m\right)  $ and $m$ is an upper bound of $P$.
\end{proof}

A simple argument now completes the proof in the general case.

\begin{theorem}
\label{Theo}If $P\subset\mathbb{R}$ is perfect, then there exists a
non-decreasing continuous function $f:\mathbb{R\rightarrow R}$ such that
$\mathbf{Sd}\left(  f\right)  =P$.
\end{theorem}

\begin{proof}
For each $n\in\mathbb{Z}$, consider the interval $\left[  n,n+1\right]  $ and
define $c_{n}\in\left]  n,n+1\right[  $ as follows: if $\left[  n,n+1\right]
\subset P$, let $c_{n}=n+1/2$; otherwise there exist $n\leqslant\alpha
<\beta\leqslant n+1$ such that $P\cap\left]  \alpha,\beta\right[
=\varnothing$, and let $c_{n}\in\left]  \alpha,\beta\right[  $. Using this
sequence $c_{n}$, define
\[
P_{n}=P\cap\left[  c_{n},c_{n+1}\right]  .
\]
These sets are perfect (the choice of the $c_{n}$ ensures that they have no
isolated points), but they may be empty. For each $n$, let $f_{n}%
:\mathbb{R}\rightarrow\left[  0,1\right]  $ be a continuous non-decreasing
function such that $\mathbf{Sd}\left(  f_{n}\right)  =P_{n}$, whose existence
is guaranteed by Proposition \ref{Pro2}. Since the union of all the sets
$P_{n}$ is $P$, we may then take
\[
f=\sum\limits_{n\in\mathbb{Z}}\frac{1}{2^{\left\vert n\right\vert }}\,f_{n}\ .
\]
\end{proof}

The following corollary is an extension to perfect sets on the circle,
obtained by considering the growth set of a lift of an
orientation-preserving circle map.

\begin{corollary}
\label{CoroGrauUm}If $P\subset\mathbb{R}$ is perfect, non-empty and
invariant under the addition of integers ($P+1=P$), then there exists a
continuous non-decreasing function $h:\mathbb{R}\rightarrow\mathbb{R}$ such
that $h\left(  x+1\right)  =h\left(  x\right)  +1$ and $\mathbf{Sd}\left(  h\right)  =P$.
\end{corollary}

\begin{proof}
If $P=\mathbb{R}$, it suffices to take $h\left(  x\right)  =x$. Otherwise
there exist $\alpha<\beta$ such that $P\cap\left]  \alpha,\beta\right[
=\varnothing$. Let $c\in\left]  \alpha,\beta\right[  $. Then the set
$\left[  c,c+1\right]  \cap P=\left]  c,c+1\right[  \cap P$ is perfect and
non-empty (because $P$ is non-empty and invariant under the addition of
integers); we may therefore apply Proposition \ref{Pro2} to this set. We
conclude that there exists a non-decreasing continuous function
$f:\mathbb{R}\rightarrow\left[  0,1\right]  $ such that $\mathbf{Sd}\left(  f\right)  =\left[  c,c+1\right]  \cap P$. Since $\mathbf{Sd}\left(  f\right)
\neq\varnothing$, we always have $f\left(  c\right)  <f\left(  c+1\right)  $,
and, rescaling $f$ if necessary, we may assume that $f\left(  c\right)  =0$
and $f\left(  c+1\right)  =1$. The required function can then be given by
\[
h\left(  x\right)  =\left\lfloor x-c\right\rfloor +f\left(  x-\left\lfloor
x-c\right\rfloor \right)  .
\]
\end{proof}

Let us now consider the case where the closed set given \textit{a priori}
may have isolated points. The construction that follows is based on the
fact (also proved in the next proposition) that every closed subset of
$\mathbb{R}$ is the closure of a countable set.

\begin{proposition}
\label{Pro3}If $F\subset\mathbb{R}$ is closed and non-empty, then there
exists a non-decreasing discontinuous function $f:\mathbb{R\rightarrow R}$
such that $\mathbf{Sd}\left(  f\right)  =F$ is the closure of the set of
discontinuities of $f$.
\end{proposition}

\begin{proof}
Consider the set $G=F\setminus F^{\circ}$. Since $G$ is closed, its
complement is open and therefore a countable union of disjoint open
intervals:
\[
\mathbb{R}\setminus G=\bigcup\limits_{k\in J}I_{k}\ ,
\]
with $J\subset\mathbb{N}$ (infinite or finite). The endpoints of each $I_{k}$
form a finite set $E_{k}=\overline{I_{k}}\setminus I_{k}\subset G$, so the
set $E=\bigcup\limits_{k\in J}E_{k}$ is countable. Since $G$ has empty
interior, we have $\overline{E}=G$. Defining
\[
D=F^{\circ}\cap\mathbb{Q}\ ,
\]
it follows that $D$ is countable and $\overline{D}=\overline{F^{\circ}}$.

We conclude that
\[
F=\overline{E\cup D}\ ,
\]
that is, $F$ is the closure of a countable set. Consider then an enumeration
of $E\cup D$ given by
\[
\left\{  c_{n}:n\in K\right\}  =E\cup D,
\]
where $K\subset\mathbb{N}$ (it may be infinite or finite; it is not empty
because $F$ is not empty), and define
\[
f\left(  x\right)  =\sum\limits_{n\in K}\frac{1}{2^{n}}\,H\left(
x-c_{n}\right)  \ ,
\]
where $H\left(  x\right)  $ is the Heaviside function: $H\left(  x\right)
=0$ if $x<0$ and $H\left(  x\right)  =1$ if $x\geqslant0$.

It is easy to check that $f$ is non-decreasing, discontinuous at each point
$c_{n}$ of the set $E\cup D$, and constant (hence continuous) on each open
interval contained in the complement of that set (hence also continuous on
the complement of $F$). We conclude that $\mathbf{Sd}\left(  f\right)
=\overline{E\cup D}=F$.
\end{proof}

\section*{Acknowledgements}

This work was funded by national funds through FCT -- Fundação para a
Ciência e a Tecnologia, I.P., under project UID/00208/2025 of the Grupo de
Física Matemática da Universidade de Lisboa
(\url{https://doi.org/10.54499/UID/00208/2025}).

This text was revised in December 2026 with the assistance of the artificial
intelligence model Claude Opus 5.5, developed by Anthropic. The revision
covered the translation into English, the language, and the detection of
typographical errors and gaps in the proofs. All changes were checked by the
author, who takes full responsibility for the content of the text.

\end{document}